\documentclass[11pt,reqno]{amsart}

\usepackage[T1]{fontenc}
\usepackage{lmodern,amsmath,amssymb,microtype}
\usepackage[margin=1.13in]{geometry}
\usepackage[hidelinks]{hyperref}
\hypersetup{
  pdftitle={Star-kernel convexity and curvature rigidity on Hadamard manifolds},
  pdfauthor={Xiaocheng Zou},
  pdfsubject={Differential geometry},
  pdfkeywords={Star-shaped domains, visibility kernels, Hadamard manifolds, sectional curvature}
}

\newtheorem{theorem}{Theorem}[section]
\newtheorem{proposition}[theorem]{Proposition}
\newtheorem{lemma}[theorem]{Lemma}
\newtheorem{corollary}[theorem]{Corollary}
\theoremstyle{remark}
\newtheorem{remark}[theorem]{Remark}

\newcommand{\Ker}{\mathcal K}
\newcommand{\R}{\mathbb R}
\newcommand{\Sec}{\operatorname{Sec}}
\newcommand{\Ric}{\operatorname{Ric}}
\newcommand{\Scal}{\operatorname{Scal}}
\newcommand{\Hess}{\operatorname{Hess}}
\newcommand{\Div}{\operatorname{div}}
\newcommand{\ip}[2]{\langle #1,#2\rangle}

\title[Star-kernel convexity and curvature rigidity]{Star-kernel convexity and curvature rigidity on Hadamard manifolds}
\author{Xiaocheng Zou}
\address{Mathematical Institute, Tohoku University, Sendai 980-8578, Japan}
\email{zou.xiaocheng.t3@dc.tohoku.ac.jp}

\begin{document}

\begin{abstract}
The star-kernel of a set in a Hadamard manifold consists of the points from
which every point of the set can be joined by a geodesic segment contained
in the set. We prove that in dimension at least three, universal geodesic
convexity of star-kernels characterizes constant sectional curvature. It
suffices to test relatively compact smooth domains whose kernels have
nonempty interior. The main construction prescribes a boundary point and its outward unit normal
while retaining two given points in the interior of the kernel, converting the
bending of an exponential hypersurface into a smooth domain with a nonconvex
kernel. We also include a self-contained proof that every star-kernel on a
Hadamard surface is geodesically convex.
\end{abstract}

\maketitle

\section{Introduction}

Let $(M^n,g)$ be a Hadamard manifold, that is, a complete, simply connected
Riemannian manifold with nonpositive sectional curvature. The
Cartan--Hadamard theorem \cite[Chapter~7, \S3]{docarmo} gives a
diffeomorphism $\exp_p:T_pM\to M$ at every $p\in M$. In particular, any two
points $a,x\in M$ are joined by a unique minimizing geodesic segment, which we
denote by $[a,x]$. We write $\log_p=\exp_p^{-1}$. The map
$(p,x)\mapsto\log_p x$ is smooth, as follows by applying the inverse
function theorem to $(p,v)\mapsto(p,\exp_p v)$ on $TM$.

For a nonempty subset $\Omega\subset M$, its \emph{star-kernel} is
\[
  \Ker(\Omega)=\{a\in\Omega:[a,x]\subset\Omega
                \text{ for every }x\in\Omega\}.
\]
The points of $\Ker(\Omega)$ are called \emph{star centers}. A set is
\emph{star-shaped} if it has a star center, and \emph{geodesically convex}
if it contains the segment joining each pair of its points.
A domain is a nonempty connected open set, and a smooth domain has
$C^\infty$ boundary. All interiors are taken in $M$.

In Euclidean space, if $a,b$ are star centers and $x\in\Omega$, the
segments from $a$ to points of $[b,x]$ fill the triangle with vertices
$a,b,x$. Hence the segment from every point of $[a,b]$ to $x$ lies in
$\Omega$. The same argument applies in the Klein model of hyperbolic
space. Hansen, Herburt, Martini, and Moszy\'nska \cite{survey} survey
Euclidean star-shaped sets. K{\i}l{\i}\c{c}man and Saleh
\cite[Lemma~1(a)]{kilicman} proved the convexity of star-kernels on
two-dimensional manifolds without conjugate points. We ask when universal
convexity of star-kernels forces the ambient sectional curvature to be
constant.

\begin{theorem}\label{thm:main}
Let $(M^n,g)$ be a Hadamard manifold with $n\geq 3$. The following are
equivalent.
\begin{enumerate}
  \item $M$ has constant sectional curvature.
  \item Every star-shaped subset of $M$ has a geodesically convex kernel.
  \item Every relatively compact smooth domain in $M$ whose kernel has
    nonempty interior has a geodesically convex kernel.
  \item For every $p\in M$ and every linear hyperplane $H\subset T_pM$,
    the hypersurface $\exp_p(H)$ is totally geodesic.
\end{enumerate}
\end{theorem}

A hypersurface is totally geodesic when its second fundamental form
vanishes. In the proof of $(3)\Rightarrow(4)$, bending of $\exp_p(H)$
gives a short geodesic with endpoints $a,b$ and midpoint $c$.
A prescribed outward normal at $p$ then produces a smooth domain containing
$c$ with $a,b$ in the interior of its kernel, while the segment from $c$ to
$p$ leaves the domain. The implication
$(4)\Rightarrow(1)$ recovers pointwise curvature isotropy and applies
Schur's lemma.

\section{Geodesic convexity and visibility}

We use the curvature convention
\[
 R(U,V)W=\nabla_U\nabla_VW-\nabla_V\nabla_UW-\nabla_{[U,V]}W,
 \qquad
 \Sec(u,v)=\ip{R(u,v)v}{u}
\]
for orthonormal $u,v$. For $y\in M$, write $X_y(x)=\log_x y$ and, for a
smooth function $u$, write $X_yu(x)=du_x(X_y(x))$.

\begin{lemma}\label{lem:dist}
For each $o\in M$, the squared distance $z(x)=d(o,x)^2$ is smooth and
geodesically convex. In particular,
\[
 X_yz(x)\leq z(y)-z(x)\qquad (x,y\in M).
\]
\end{lemma}
\begin{proof}
Smoothness follows from $z(x)=|\log_o x|^2$. Let $\gamma(t)$ be an
affinely parametrized geodesic and set
$\sigma(t,s)=\exp_o(s\log_o\gamma(t))$ for $0\leq s\leq1$.
Write $T=\partial_s\sigma$, $V=\partial_t\sigma$, and let
$D_s,D_t$ denote covariant differentiation along the variation.
Since $D_sT=0$ and $D_tT=D_sV$, differentiation of
$E(t)=\tfrac12\int_0^1|T|^2\,ds=\tfrac12 z(\gamma(t))$
and integration by parts give
$E'(t)=\ip{V}{T}|_{s=0}^{s=1}$.
At both endpoints $D_tV=0$, because the initial point is fixed and
the terminal point traces $\gamma$. The commutation formula
$D_sD_tT-D_tD_sT=R(T,V)T$ gives the Jacobi equation
$D_s^2V=-R(V,T)T$. It follows that
\[
 E''(t)=\ip{V}{D_sV}\big|_{s=0}^{s=1}
       =\int_0^1\bigl(|D_sV|^2-\ip{R(V,T)T}{V}\bigr)\,ds
       \geq0.
\]
The last inequality uses $\Sec\leq0$. Finally, apply convexity to
$\gamma(t)=\exp_x(t\log_x y)$ on $[0,1]$ and differentiate the chord
inequality at $t=0$.
\end{proof}

\begin{proposition}[Boundary criterion]\label{prop:boundary}
Let $\Omega$ be a relatively compact $C^2$ domain with outward unit
normal $\nu_\Omega$. For $a\in\Omega$,
\begin{align*}
 a\in\Ker(\Omega)
 &\quad\Longleftrightarrow\quad
  \ip{\log_p a}{\nu_\Omega(p)}\leq0
  \quad\text{for all }p\in\partial\Omega,\\
 a\in\operatorname{int}\Ker(\Omega)
 &\quad\Longleftrightarrow\quad
  \ip{\log_p a}{\nu_\Omega(p)}<0
  \quad\text{for all }p\in\partial\Omega.
\end{align*}
\end{proposition}
\begin{proof}
If $a$ is a star center, approximate $p\in\partial\Omega$ by points
of $\Omega$. Continuity of the segments gives $[p,a]\subset
\overline\Omega$. Let $\rho$ be signed distance to the boundary in
a tubular neighborhood, with $\rho<0$ in $\Omega$.
Along $s\mapsto\exp_p(s\log_p a)$, the right derivative of $\rho$
at $s=0$ is nonpositive. It equals
$\ip{\log_p a}{\nu_\Omega(p)}$ because
$\nabla\rho(p)=\nu_\Omega(p)$.

For the converse, the forward flow of $X_a$ is
\[
  \Phi_t^a(x)=\exp_a(e^{-t}\log_a x).
\]
Indeed, for $\sigma(s)=\exp_a(s\log_a x)$ the geodesic
$u\mapsto\sigma((1-u)s)$ runs from $\sigma(s)$ to $a$, so
$X_a(\sigma(s))=-s\dot\sigma(s)$ for $s>0$. Taking $s=e^{-t}$
gives the flow formula. By hypothesis, $d\rho(X_a)\leq0$ on the
boundary. In a smaller inner collar, compare $d\rho(X_a)(x)$
with its value at the normal projection of $x$ to $\partial\Omega$.
Since $\rho$ is $C^2$, the derivative of $d\rho(X_a)$ is bounded
on the compact closure of that collar. Integrating along the normal
segment gives
\[
  d\rho(X_a)(x)\leq C|\rho(x)|
\]
for a constant $C\geq0$. If an interior trajectory first reached the
boundary at a finite time $T$, it would lie in that collar for
$t_0\leq t<T$ with $t_0<T$. On that interval
$u(t)=-\rho(\Phi_t^a(x))$ would satisfy $u'(t)\geq-Cu(t)$.
Thus $u(t)\geq e^{-C(t-t_0)}u(t_0)>0$, which by continuity is
incompatible with $u(T)=0$. Thus the flow remains in $\Omega$ and traces
$[x,a)\subset\Omega$; since $a\in\Omega$, we obtain $[x,a]\subset\Omega$.

If all boundary inequalities are strict, compactness of the boundary
and continuity make them strict throughout a neighborhood of $a$ in
$\Omega$. Conversely, if $a\in\Ker(\Omega)$ and equality holds at $p$,
then
\[
 a_\varepsilon=
 \exp_p\bigl(\log_p a+\varepsilon\nu_\Omega(p)\bigr)
\]
lies in $\Omega$ for all sufficiently small $\varepsilon>0$ and
violates the inequality at $p$. Hence $a\notin\operatorname{int}\Ker(\Omega)$.
\end{proof}

\section{A smooth domain with a prescribed boundary normal}

\begin{lemma}[Smooth maximum]\label{lem:max}
For every $\delta>0$ there is a smooth function
$m_\delta:\R^2\to\R$ such that
\[
 \max(u,v)\leq m_\delta(u,v)\leq\max(u,v)+\delta,\qquad
 m_\delta(u,v)=\max(u,v)\quad\text{if }|u-v|\geq\delta.
\]
Its two partial derivatives are nonnegative and sum to one.
\end{lemma}
\begin{proof}
Let $\eta_\delta$ be a nonnegative even smooth probability density on
$\R$ supported in $(-\delta,\delta)$. Set
\[
 m_\delta(u,v)=\frac{u+v+\theta_\delta(u-v)}{2},
 \qquad \theta_\delta=|\cdot|*\eta_\delta .
\]
Evenness gives zero first moment. Jensen's inequality and the triangle
inequality give $|s|\leq\theta_\delta(s)\leq |s|+\delta$.
For $|s|\geq\delta$ the integrand $|s-r|$ is affine on the support of
$\eta_\delta(r)$, so $\theta_\delta(s)=|s|$. Convolution preserves the
$1$-Lipschitz bound on the absolute value, hence
$|\theta_\delta'|\leq1$, which gives the partial derivative claims.
\end{proof}

\begin{lemma}[Prescribed boundary normal]\label{lem:normal}
Fix distinct points $p,c\in M$, a unit vector $\nu\in T_pM$, and set
$r=d(p,c)$. Suppose $a,b\in B(c,r)$ satisfy
\[
 \ip{\log_p a}{\nu}<0,\qquad \ip{\log_p b}{\nu}<0.
\]
For all sufficiently small $\varepsilon>0$ there is a relatively compact
smooth domain $\Omega\subset B(c,r+\varepsilon)$ such that
\[
 p\in\partial\Omega,\qquad \nu_\Omega(p)=\nu,\qquad
 a,b\in\operatorname{int}\Ker(\Omega),\qquad c\in\Omega .
\]
\end{lemma}
\begin{proof}
Choose a smooth function $\psi$ on $M$ with $\psi(p)=0$ and
$d\psi_p=\ip{\nu}{\cdot}$. One can multiply the corresponding linear
function in normal coordinates by a smooth cutoff equal to one near
$p$ and supported in the coordinate neighborhood, then extend by zero.
For $y\in\{a,b\}$ we have $X_y\psi(p)=\ip{\log_p y}{\nu}<0$.
There exists an open neighborhood $W$ of $p$ on which both
$X_a\psi$ and $X_b\psi$ are strictly negative.

Extend the geodesic from $p$ through $c$ to the point $o$ at
distance $r$ beyond $c$ and put $z(x)=d(o,x)^2$. The triangle
inequality gives $z\leq4r^2$ on $\overline B(c,r)$, with equality
only at $p$. Indeed, equality requires $d(c,x)=r$ and places $c$
on the minimizing segment from $o$ to $x$. The segment from $o$
through $c$ has a unique geodesic continuation, and the prescribed
distance determines $x=p$. Since closed balls are compact, there
are thresholds $\tau_0<\tau_1<4r^2$ such that $\tau_0$ exceeds
$z(a),z(b),z(c)$ and every value of $z$ on $\overline B(c,r)\setminus W$.
For all sufficiently small $\varepsilon>0$,
\begin{equation}\label{eq:localization}
 \overline B(c,r+\varepsilon)\cap\{z\geq\tau_0\}\subset W.
\end{equation}
Otherwise a sequence of points violating the inclusion for
$\varepsilon\downarrow0$ would have a limit in
$\overline B(c,r)\setminus W$ with $z\geq\tau_0$.

Fix such an $\varepsilon$. Choose
$L>1+\max_{\overline B(c,r+\varepsilon)}|\psi|$ and a smooth
nonincreasing $h:\R\to[0,L]$ equal to $L$ for $s\leq\tau_0$ and
to zero for $s\geq\tau_1$. For example, take
$h(s)=L\int_s^\infty\eta(t)\,dt$ with $\eta$ a nonnegative smooth
probability density supported in $(\tau_0,\tau_1)$. Define
\[
 F(x)=d(c,x)^2-(r+\varepsilon)^2,\qquad
 G(x)=\psi(x)-h(z(x)).
\]
Both functions are strictly negative at $a,b,c$. Near $p$ we have
$G=\psi$, and $F(p)<0$.

For $y\in\{a,b\}$, Lemma~\ref{lem:dist} gives
\[
 X_yF(x)\leq F(y)-F(x),\qquad X_yz(x)\leq z(y)-z(x).
\]
In particular, $X_yF<0$ wherever $F>F(y)$. Whenever $F(x)\leq0$
and $G(x)\geq-1/2$, we have $z(x)>\tau_0$ since otherwise
$G(x)=\psi(x)-L<-1$. Then $x\in W$ by
\eqref{eq:localization} and $X_yz(x)<0$ because $z(y)<\tau_0$.
Using $h'\leq0$ gives
\begin{equation}\label{eq:inward-g}
 X_yG(x)=X_y\psi(x)-h'(z(x))X_yz(x)\leq X_y\psi(x)<0.
\end{equation}

Set $J(x)=m_\delta(F(x),G(x))$ and $\Omega=\{J<0\}$ for
$\delta>0$ sufficiently small. The bounds in Lemma~\ref{lem:max}
show that $\Omega\subset B(c,r+\varepsilon)$ and that $a,b,c\in\Omega$
when $\delta$ is small. At any point where $J=0$,
$F,G\leq0$ and $\max(F,G)\geq-\delta$. If either partial
derivative of $m_\delta$ is positive at $(F,G)$, the corresponding
argument is within $\delta$ of $\max(F,G)$. In fact, when one
argument is smaller by at least $\delta$, the partial derivative in
that argument vanishes by the exact maximum property and smoothness.
Thus every positively weighted argument is at least $-2\delta$.
Choose $\delta$ so that $-2\delta>F(a),F(b)$ and
$2\delta<1/2$. If the $F$ term has positive weight, then $X_yF<0$.
If the $G$ term has positive weight, then
\eqref{eq:inward-g} gives $X_yG<0$. The weights sum to one,
so $X_yJ<0$ on $\{J=0\}$ for $y=a,b$.

It follows that $0$ is a regular value of $J$ and that
$\partial\Omega=\{J=0\}$ is a smooth compact hypersurface.
To see connectedness, fix $x\in\Omega$ and consider $\Phi_t^a(x)$.
At a first boundary time the differentiable function
$t\mapsto J(\Phi_t^a(x))$ would have a nonnegative derivative,
whereas $X_aJ<0$ there. Consequently $[x,a]$
lies in $\Omega$, and $\Omega$ is connected. On the boundary the
outward unit normal is $\nabla J/|\nabla J|$. The inequalities
$X_yJ<0$ and Proposition~\ref{prop:boundary} place $a,b$ in
$\operatorname{int}\Ker(\Omega)$.

Finally, choose also $\delta<-F(p)$. As $G(p)=0$,
$G-F>\delta$ near $p$, so $J=G=\psi$ on a neighborhood of $p$.
Thus $p\in\partial\Omega$ and $\nu_\Omega(p)=\nabla\psi(p)=\nu$.
\end{proof}

\section{Proof of the rigidity theorem}

\begin{proof}[Proof of Theorem~\ref{thm:main}]
\noindent\emph{$(1)\Rightarrow(2)$.}
First we explain the straight-segment models used in this implication.
If $\Sec=K$ is constant, the metric in geodesic polar coordinates at
$o\in M$ is
\begin{equation}\label{eq:polar}
  dr^2+s_K(r)^2 g_{\mathbb S^{n-1}},\qquad
  s_0(r)=r,\qquad
  s_{-\kappa^2}(r)=\frac{\sinh(\kappa r)}{\kappa}\quad(\kappa>0).
\end{equation}
Indeed, varying the initial unit direction of a radial geodesic yields
a Jacobi field with $J(0)=0$ and $D_rJ(0)=w$ perpendicular to the
initial direction. The field is $s_K(r)P_rw$, where $P_r$ is parallel
transport along the radial geodesic, by the Jacobi equation
$s_K''+Ks_K=0$ with $s_K'(0)=1$. The radial vector is unit and
orthogonal to these angular fields, giving \eqref{eq:polar}.
The coordinates are global away from $o$ by Cartan--Hadamard.

For $K=0$, this gives a Euclidean model by identifying $T_oM$ with
$\R^n$. For $K<0$, rescale the metric by a constant to have $K=-1$.
In polar coordinates the map
\[
 (r,\omega)\longmapsto(\cosh r,\sinh r\,\omega)
\]
identifies $M$ with the sheet $x_0>0$ of
$-x_0^2+|x'|^2=-1$ in $\R^{n+1}$.
Indeed the metric induced by $-dx_0^2+|dx'|^2$ is
$dr^2+\sinh^2r\,g_{\mathbb S^{n-1}}$.
These identifications extend smoothly across $o$ in normal
coordinates. On the hyperboloid, if $x$ is a point and $v$
is a unit tangent vector, the curve $\cosh(t)x+\sinh(t)v$
is a unit-speed geodesic. Its ambient acceleration equals its
position vector, which is orthogonal to the hyperboloid with respect to the
Lorentzian inner product. The Klein
projection $(x_0,x')\mapsto x'/x_0$ is a diffeomorphism onto
the Euclidean unit ball. It maps the geodesic to the line given by
intersecting $\operatorname{span}\{x,v\}$ with $x_0=1$.
Consequently each geodesic segment maps onto the Euclidean segment
between its images.

Work now in either straight-segment model. For $a,b\in\Ker(\Omega)$
and $x\in\Omega$, the edge $[b,x]$ is in $\Omega$, and all segments
from $a$ to that edge are in $\Omega$. Their union is the closed
triangle with vertices $a,b,x$. In fact, a convex combination
$\lambda a+\mu b+\eta x$ with $\mu+\eta>0$ lies on the segment from
$a$ to $(\mu b+\eta x)/(\mu+\eta)$ on the opposite edge. It
follows that for every $c\in[a,b]$, the segment $[c,x]$ lies in
$\Omega$. This holds for all $x\in\Omega$, so $c\in\Ker(\Omega)$.

\medskip
\noindent\emph{$(2)\Rightarrow(3)$.}
A domain whose kernel has nonempty interior is star-shaped.

\medskip
\noindent\emph{$(3)\Rightarrow(4)$.}
Fix $p\in M$ and a linear hyperplane $H\subset T_pM$ with unit
normal $\nu$. Write $\Sigma=\exp_p(H)$ and
$f(x)=\ip{\log_p x}{\nu}$, a regular defining function for $\Sigma$.
For $v$ tangent to $\Sigma$, $\Hess f(v,v)$ equals
$|\nabla f|$ times the second fundamental form evaluated at $(v,v)$
with the convention $\mathrm{II}(v,v)=
\langle\nabla_v(\nabla f/|\nabla f|),v\rangle$.
This follows by differentiating the unit normal and using $df(v)=0$.

If $\Sigma$ has nonzero second fundamental form, there are
$q\in\Sigma$ and a unit $v\in T_q\Sigma$ with
$\Hess f_q(v,v)\ne0$. After reversing $\nu$ if necessary, assume this
quantity is negative. In normal coordinates centered at $p$ the
function $f$ is linear and the Christoffel symbols vanish at $p$,
so $\Hess f_p=0$ and $q\ne p$. Along $s\mapsto\exp_q(sv)$,
the value and first derivative of $f$ vanish at $s=0$ and the second
derivative is negative. We can therefore fix
$0<t<d(p,q)/2$ such that $f(\exp_q(\pm tv))<0$.

Move $q$ a small positive distance along the geodesic with initial
direction $\nabla f(q)/|\nabla f(q)|$, and call the resulting point
$c$. Parallel transport $v$ along this short geodesic to a unit
vector $v_c$. Set $a=\exp_c(-tv_c)$ and $b=\exp_c(tv_c)$.
For $c$ sufficiently close to $q$ the strict endpoint inequalities
persist, while $f(c)>0$ by the choice of direction. Also
$d(c,a)=d(c,b)=t<d(p,c)$, and $c$ is the midpoint of $[a,b]$.
Lemma~\ref{lem:normal} produces a relatively compact smooth domain
containing $c$ with $a,b\in\operatorname{int}\Ker(\Omega)$ and
outward unit normal $\nu$ at $p\in\partial\Omega$.
Since $\ip{\log_p c}{\nu}=f(c)>0$, the necessary boundary condition
in Proposition~\ref{prop:boundary} excludes $c$ from $\Ker(\Omega)$.
This contradicts (3), proving (4).

\medskip
\noindent\emph{$(4)\Rightarrow(1)$.}
Fix $p\in M$ and orthonormal $u,v\in T_pM$. For each hyperplane
$H$ containing $u,v$, the hypersurface $\exp_p(H)$ is totally
geodesic and has tangent space $H$ at $p$. Covariant differentiation of
vector fields tangent to $\exp_p(H)$ along tangent directions therefore
remains tangent to $\exp_p(H)$, so $R(u,v)v\in H$. The intersection of all such $H$
is $\operatorname{span}\{u,v\}$. Since $R(u,v)v$ is orthogonal
to $v$, we obtain $R(u,v)v=\Sec(u,v)u$.

For fixed unit $v$, every nonzero $u\in v^\perp$ is thus an
eigenvector of the linear map $u\mapsto R(u,v)v$. Applying the
map to a sum of two linearly independent eigenvectors shows their
eigenvalues agree. Write the common value as $k_p(v)$. For any
two unit vectors $v,w$, there is a unit vector $z$ perpendicular
to both because $n\geq3$. Symmetry of sectional curvature gives
\[
 k_p(v)=\Sec(v,z)=k_p(z)=\Sec(w,z)=k_p(w).
\]
All sectional curvatures at $p$ equal a common value $k(p)$.
Schur's lemma \cite[Chapter~4, Exercise~8]{docarmo} makes $k$
constant. To see this, pointwise isotropy gives
$\Ric=(n-1)k g$ and $\Scal=n(n-1)k$, so $k$ is smooth.
The contracted second Bianchi identity
$\Div\Ric=\tfrac12\,d\Scal$ yields
$(n-1)dk=\tfrac12 n(n-1)dk$. Since $n\geq3$, this yields $dk=0$,
so $k$ is constant because $M$ is connected.
\end{proof}

\begin{corollary}
The Hadamard manifold $\mathbb H^2\times\R$ admits a relatively
compact smooth domain whose kernel has nonempty interior and is
not geodesically convex.
\end{corollary}
\begin{proof}
The product connection acts factorwise. For orthonormal
$u=(u_1,u_2),v=(v_1,v_2)$, the sectional curvature is
$-(|u_1|^2|v_1|^2-\ip{u_1}{v_1}^2)$, where the first components
are tangent to $\mathbb H^2$. The product is complete, simply
connected, and has $\Sec\leq0$. The curvature is $-1$ on the
hyperbolic tangent planes and zero on mixed planes.
Apply Theorem~\ref{thm:main}.
\end{proof}

\section{Hadamard surfaces}

\begin{proposition}\label{prop:surface}
Every star-shaped subset of a Hadamard surface has a geodesically
convex kernel.
\end{proposition}

\begin{proof}
Take $a,b\in\Ker(\Omega)$ and $x\in\Omega$. If these points lie
on one geodesic, then $[c,x]\subset[a,x]\cup[b,x]\subset\Omega$
for all $c\in[a,b]$. Otherwise the three edges form a simple
closed curve. Indeed, distinct edges meeting away from their
common vertex would coincide between that vertex and the
intersection point and hence lie on the same complete geodesic.

Consider the fan $\{\exp_a(s\log_a y):y\in[b,x],\ 0\leq s\leq1\}$.
Two different fan segments cannot meet away from $a$. Such a
meeting would force them to lie on the same ray from $a$, and that
ray would contain two points of $[b,x]$, forcing collinearity.
The fan therefore defines a continuous injection from a closed
triangle, obtained by collapsing $\{0\}\times[b,x]$ in
$[0,1]\times[b,x]$. Its boundary maps onto the three geodesic
edges. Since the surface is diffeomorphic to $\R^2$, the Jordan
curve theorem gives two complementary components, only one of
which is bounded. By invariance of domain, the image of the open
triangle is open. It is also relatively closed in the complement
of the three edges, because the closed triangle has compact image.
The image of the open triangle is connected and bounded in the
plane coordinates, so it equals the bounded component. Thus
the fan fills the closed Jordan disk.

Since $[b,x]\subset\Omega$ and $[a,y]\subset\Omega$ for every $y\in[b,x]$, the
whole disk lies in $\Omega$. The fan from $x$ over $[a,b]$ fills
the same disk by the same argument, so $[x,c]\subset\Omega$ for
each $c\in[a,b]$. This proves the claim since $x$ was arbitrary.
\end{proof}

\begin{remark}
For instance, the metric $dx^2+(1+x^2)^2dy^2$ on $\R^2$ is
complete and has Gaussian curvature $-2/(1+x^2)$. To check
completeness, its distance dominates the Euclidean distance, and
on each compact subset of $\R^2$ the metric is uniformly equivalent to the
Euclidean metric. For $g=dx^2+w(x)^2dy^2$, the only nonzero
Christoffel symbols are $\Gamma^x_{yy}=-ww'$ and
$\Gamma^y_{xy}=\Gamma^y_{yx}=w'/w$. They give
$R(\partial_x,\partial_y)\partial_y=-ww''\partial_x$, so the
Gaussian curvature is $-w''/w$. Thus Proposition~\ref{prop:surface}
holds even when the curvature varies.
\end{remark}

\section*{Acknowledgments}
The author is grateful to Professor Takumi Yokota for valuable discussions
and helpful comments.

\section*{Use of AI}
The author used OpenAI's ChatGPT 6.2 to prepare this manuscript and to
assist in developing the smooth construction in Lemma~\ref{lem:normal},
which is used in the proof of $(3)\Rightarrow(4)$.

\end{document}